\documentclass[12pt,a4paper]{amsart}
\usepackage{amsmath,amssymb}
\usepackage{a4,latexsym}
\usepackage{enumitem}
\usepackage[hidelinks,hyperfootnotes=false]{hyperref}
\hypersetup{unicode=true,hidelinks,pdftitle={Isomorphisms between the reduced finitary power monoids of groups},pdfauthor={Yongjie Peng, Liu Jing, LuFeiFan}}
\newtheorem{theorem}{Theorem}[section]
\newtheorem{lemma}[theorem]{Lemma}

\newtheorem{proposition}[theorem]{Proposition}

\newtheorem{remark}[theorem]{Remark}
\newcommand{\M}{\mathcal P_{\mathrm{fin},1}}
\newcommand{\Aut}{\operatorname{Aut}}
\newcommand{\ord}{\operatorname{ord}}
\newcommand{\id}{\operatorname{id}}
\numberwithin{equation}{section}
\setlist[enumerate]{label=\textup{(\arabic*)},leftmargin=2.3em}
\date{}
\newcommand{\StabL}{\operatorname{Stab}_{L}}
\begin{document}
\raggedbottom
\title[Isomorphisms of reduced finitary power monoids]{Isomorphisms between the reduced finitary power monoids of groups}
\author{Yongjie Peng}
\author{Liu Jing}
\author{LuFeiFan}
\email[Yongjie Peng]{\href{mailto:yongjiepeng0410@gmail.com}{yongjiepeng0410@gmail.com}}
\email[Liu Jing]{\href{mailto:liujing23@mails.tsinghua.edu.cn}{liujing23@mails.tsinghua.edu.cn}}
\email[LuFeiFan]{\href{mailto:2165413518@qq.com}{2165413518@qq.com}}
\begin{abstract}
Let $G$ and $K$ be groups with identity elements $1_G$ and $1_K$, respectively. The family $\M(G)$ consisting of all finite subsets of $G$ containing $1_G$ is a monoid with identity $\{1_G\}$ under the setwise multiplication induced by that of $G$. Let $F:\M(G)\to\M(K)$ be an isomorphism. We prove that the pullback of $F$, i.e., the bijection $g:G\to K$ defined by $F(\{1_G,x\})=\{1_K,g(x)\}$ for any $x\in G$, is a group isomorphism. Hence $\M(G)\cong\M(K)$ if and only if $G\cong K$. Moreover, if $G$ is not isomorphic to the Klein four-group, then $F(X)=\{g(x):x\in X\}$ for any $X\in\M(G)$. In particular, $\Aut(\M(G))\cong\Aut(G)$ in this case.
\end{abstract}
\maketitle
\begingroup
\renewcommand{\thefootnote}{}
\footnotetext{\begin{tabular}[t]{@{}l@{\quad}l@{}}
Yongjie Peng & \href{mailto:yongjiepeng0410@gmail.com}{\texttt{yongjiepeng0410@gmail.com}}\\
Liu Jing & \href{mailto:liujing23@mails.tsinghua.edu.cn}{\texttt{liujing23@mails.tsinghua.edu.cn}}\\
LuFeiFan & \href{mailto:2165413518@qq.com}{\texttt{2165413518@qq.com}}
\end{tabular}}
\endgroup

\section{Introduction}

Let $H$ be a semigroup. Endowed with the setwise multiplication induced by $H$, the family of all nonempty subsets of $H$ forms a semigroup, hereinafter denoted by $\mathcal P(H)$. The family $\mathcal P_{\mathrm{fin}}(H)$ of all nonempty finite subsets of $H$ is a subsemigroup of $\mathcal P(H)$. More explicitly, the operation is defined by
\[
 XY:=\{xy:x\in X,\ y\in Y\},\qquad\text{for all }X,Y\in\mathcal P(H).
\]
We call $\mathcal P(H)$ and $\mathcal P_{\mathrm{fin}}(H)$ the large power semigroup and the finitary power semigroup of $H$, respectively.

In particular, if $H$ is a monoid with identity $1_H$, then $\mathcal P(H)$ and $\mathcal P_{\mathrm{fin}}(H)$ are monoids too. Their identity is the singleton $\{1_H\}$. Moreover, under the same setwise multiplication,
\[
 \mathcal P_1(H):=\{X\subseteq H:1_H\in X\}
 \quad\text{and}\quad
 \M(H):=\mathcal P_1(H)\cap\mathcal P_{\mathrm{fin}}(H)
\]
are submonoids of $\mathcal P(H)$ and $\mathcal P_{\mathrm{fin}}(H)$, respectively. We call $\mathcal P_1(H)$ the reduced large power monoid and $\M(H)$ the reduced finitary power monoid of $H$.

\begin{remark}
\upshape
When $H$ is an additively written semigroup, the same convention is adopted for $\mathcal P(H)$ and its subsemigroups. The operation on $\mathcal P(H)$ is then called setwise addition, and it is explicitly defined by
\[
 X+Y:=\{x+y:x\in X,\ y\in Y\},\qquad\text{for all }X,Y\in\mathcal P(H).
\]
Accordingly, if $H$ is a monoid with identity $0_H$, we use $\mathcal P_0(H)$ in place of $\mathcal P_1(H)$ and $\mathcal P_{\mathrm{fin},0}(H)$ in place of $\M(H)$.
\end{remark}

Power semigroups first appeared explicitly in a 1950 paper of Ballieu~\cite{Ballieu}, and their systematic study was started by Tamura and Shafer~\cite{TS} in the late 1960s. In recent years, power semigroups have been studied from several perspectives, including their algebraic structure, their factorization properties, and their connections with arithmetic combinatorics (see, e.g., \cite{AT,FT}). For more details about the arithmetic of power monoids, we refer the reader to the survey of Tringali~\cite{TrSurvey}.

Let $\mathbb N$ and $\mathbb Z$ be the additive monoid of nonnegative integers and the additive group of integers, respectively. Denote by $\Aut(H)$ the automorphism group of a semigroup $H$. The study of the automorphisms of power semigroups can be traced back to Byrd et al. In particular, it is proved in \cite[Theorem~4]{BLPS78} that $\Aut(\mathcal P_{\mathrm{fin}}(H))$ is isomorphic to $\Aut(H)$ for a periodic locally dihedral group $H$ with $|H|>5$, and in \cite[Theorem~9]{BLPS84} that $\Aut(\mathcal P_{\mathrm{fin}}(\mathbb Z))$ is a splitting extension of $\mathbb Z$ by the Klein four-group. The latter result does not completely determine the structure of $\Aut(\mathcal P_{\mathrm{fin}}(\mathbb Z))$. This was recently achieved by Tringali and Wen~\cite[Theorem~3.5]{TW}, who proved that $\Aut(\mathcal P_{\mathrm{fin}}(\mathbb Z))$ is isomorphic to the direct product of a cyclic group of order two and the infinite dihedral group.

It is also natural to ask whether two semigroups with isomorphic large power semigroups are isomorphic. In 1973, Mogiljanskaja~\cite{Mog} gave a negative answer to this question in general. For inverse semigroups $H$ and $K$, Liu and Tringali~\cite[Corollaries~3.6 and~4.3]{LT} proved that every isomorphism from $\mathcal P(H)$ to $\mathcal P(K)$ or from $\mathcal P_{\mathrm{fin}}(H)$ to $\mathcal P_{\mathrm{fin}}(K)$ maps singletons bijectively onto singletons and hence induces an isomorphism from $H$ to $K$. More recently, Damele and Loi~\cite[Theorem~A]{DL} gave an affirmative answer to the question whenever at least one of the two semigroups is a monoid.

For reduced finitary power monoids, Tringali and Yan~\cite[Corollary~2.6]{TYnum} proved that two numerical monoids (i.e., cofinite submonoids of $\mathbb N$) with isomorphic reduced finitary power monoids are equal, confirming a conjecture of Bienvenu and Geroldinger~\cite[Conjecture~4.7]{BG}. However, Rago~\cite[Corollary~3]{RC} constructed two nonisomorphic commutative cancellative monoids whose reduced finitary power monoids are isomorphic.

In this paper, we focus on isomorphisms between the reduced finitary power monoids of groups. Let $H$ and $K$ be monoids. Each isomorphism $g:H\to K$ induces an isomorphism $g^*:\M(H)\to\M(K)$ defined as follows:
\[
 g^*(X)=g[X]:=\{g(x):x\in X\},\qquad\text{for all }X\in\M(H).
\]
We call $g^*$ the augmentation of $g$ and we say that an automorphism of $\M(H)$ is inner if it is the augmentation of an automorphism of $H$.

It is easy to verify that this gives a group monomorphism
\[
 \Phi:\Aut(H)\longrightarrow\Aut(\M(H)),\qquad g\longmapsto g^*.
\]

It is natural to ask whether $\Phi$ is an isomorphism. In other words, is each automorphism of $\M(H)$ inner? Byrd et al.~\cite[Theorem~1]{BLPS84} and Tringali and Yan~\cite[Theorem~3.2]{TYaut} showed that the only non-trivial automorphism of $\mathcal P_{\mathrm{fin},0}(\mathbb N)$ is given by $X\longmapsto\max X-X$. This proves that, in general, $\Phi$ is not surjective since $\Aut(\mathbb N)$ is trivial. More recently,~Bhowmik and Tringali~\cite[Theorem~1.2]{BT} showed that $\Aut(\mathcal P_{\mathrm{fin},0}(H))$ is trivial for every numerical monoid $H\ne\mathbb N$.

Wong et al.~\cite[Theorem~1.3]{WXZW} proved that all automorphisms of $\mathcal P_{\mathrm{fin},0}(\mathbb Z)$ are inner and hence gave an affirmative answer to a conjecture proposed by Tringali and Wen~\cite[Section~4]{TW}. Rago~\cite[Example~2 and Theorem~13]{Rago} proved that for a finite abelian group $G$, the map $\Phi$ is an isomorphism if and only if $G$ is not isomorphic to the Klein four-group. In \cite[Theorem~3.4]{PD}, we proved that all automorphisms of $\M(G)$ are inner if $G$ is an infinite abelian group.

For two groups $G$ and $K$, Tringali and Yan asked whether $\M(G)\cong\M(K)$ implies $G\cong K$ (see the question following \cite[Corollary~5.2]{TY}). Let $F:\M(G)\to\M(K)$ be an isomorphism with pullback $g:G\to K$ (see Lemma~\ref{lem:pullback-pre}). Tringali and Yan~\cite[Theorem~5.1]{TY} showed that $g$ is an isomorphism if at least one of $G$ and $K$ is a torsion group. If both groups are abelian and $G$ contains an element of infinite order, the same conclusion follows from a theorem of Rago~\cite[Theorem~14]{RI}.

In this paper, we show that the pullback of $F$ is a group isomorphism for arbitrary groups $G$ and $K$. This gives an affirmative answer to the question of Tringali and Yan. Moreover, if $G$ is not isomorphic to the Klein four-group, then $F=g^*$. In particular, all automorphisms of $\M(G)$ are inner in this case (Theorem~\ref{thm:main}).

\section{Notation and preliminary results}

We use the conventions of \cite{Ho95} for semigroups and monoids. Let $H$ be a monoid written multiplicatively. Then an element $x\in H$ is right (resp.\ left) cancellative if $yx=zx\Longrightarrow y=z$ (resp.\ $xy=xz\Longrightarrow y=z$) for any $y,z\in H$. We call $H$ cancellative if each of its elements is both right and left cancellative. Let $X$ be a nonempty subset of $H$ and let $a\in H$. We write
\[
 aX:=\{ax:x\in X\},\qquad Xa:=\{xa:x\in X\}.
\]
For a positive integer $n$, let $X^n$ be the product of $n$ copies of $X$ and put $X^0=\{1_H\}$. We denote by $C_n$ the cyclic group of order $n$. The cardinality of a set $X$ is denoted by $|X|$. We denote by $\ord(a)$ the order of $a$, i.e., the cardinality of $\{a^n:n\in\mathbb N\}$. An element of finite order is called a torsion element. A monoid is torsion if all its elements have finite order.

Let $G$ be a group. We write $1$ for its identity when there is no danger of confusion. For $x\in G$ and $\varnothing\ne X\subseteq G$, put $P_x=\{1,x\}$ and $X^{-1}=\{y^{-1}:y\in X\}$. An element of order two is called an involution. We denote by $Z(G)$ the center of $G$ and by $V_4=C_2\times C_2$ the Klein four-group.

For $A,B\in\M(G)$, we say that $A$ is a left divisor of $B$ (or, equivalently, $B$ is a right multiple of $A$) and write $A\mid_L B$ if $A\cdot X=B$ for some $X\in\M(G)$.

Let $G$ act on $\mathcal P(G)$ by left multiplication, i.e., $h\cdot Q=hQ$ for $h\in G$ and $Q\in\mathcal P(G)$. We call
\[
\StabL(Q):=\{g\in G:gQ=Q\}
\]
the left stabilizer of $Q$. Put $H=\StabL(Q)$. Then $Q=HQ=\bigcup_{q\in Q}Hq$ is a union of right cosets of $H$. Hence $|H|$ divides $|Q|$ whenever $Q$ is finite.

We start with a result of Tringali and Yan.

\begin{lemma}[{\cite[Corollary~3.3 and Definition~3.4]{TY}}]\label{lem:pullback-pre}
Let $H$ and $K$ be monoids, and let $F:\M(H)\to\M(K)$ be an isomorphism. Then there is a unique bijection $g:H\to K$, called the pullback of $F$, such that
\[
 F(\{1_H,x\})=\{1_K,g(x)\},\qquad\text{for all }x\in H.
\]
In particular, $g(1_H)=1_K$.
\end{lemma}

We need the following properties of the pullback, also due to Tringali and Yan.

\begin{proposition}[{\cite[Propositions~4.1, 4.3 and~4.7]{TY}}]\label{prop:TY}
Let $H$ and $K$ be monoids, and let $g$ be the pullback of an isomorphism $F:\M(H)\to\M(K)$.
\begin{enumerate}[label=\textup{(\arabic*)}]
\item For every $x\in H$, we have $\ord(g(x))=\ord(x)$.
\item If $H$ and $K$ are cancellative, then $g(x^m)=g(x)^m$ for all $x\in H$ and $m\in\mathbb N$.
\item If $H$ and $K$ are cancellative and $x,y\in H$ are torsion elements, then $g(xy)=g(x)g(y)$.
\end{enumerate}
\end{proposition}

In particular, parts~(1) and~(3) of Proposition~\ref{prop:TY} yield the following theorem of Tringali and Yan.

\begin{theorem}[{\cite[Theorem~5.1]{TY}}]\label{thm:torsion-pullback-pre}
Let $H$ and $K$ be cancellative monoids, and suppose at least one of them is torsion. Let $F$ be an isomorphism from $\M(H)$ to $\M(K)$. Then the pullback of $F$ is an isomorphism from $H$ to $K$, and both $H$ and $K$ are groups.
\end{theorem}

Rago~\cite[Theorem~13]{Rago} studied the properties of the pullback for finite abelian groups and proved the following result.

\begin{theorem}\label{thm:rago-pre}
Let $G$ be a finite abelian group with $G\not\cong V_4$. Then all automorphisms of $\M(G)$ are inner.
\end{theorem}

\begin{lemma}\label{lem:normalize}
Let $G$ and $K$ be groups, and let $F:\M(G)\to\M(K)$ be an isomorphism whose pullback $g:G\to K$ is a group isomorphism. Then $F_0=(g^*)^{-1}\circ F$ fixes every $P_x$ with $x\in G$, and $F=g^*$ if and only if $F_0=\id$.
\end{lemma}
\begin{proof}
Since $F$ and $g^*$ share the same pullback $g$, we have $F_0(P_x)=P_x$ for any $x\in G$.
\end{proof}

\section{The main theorem}

\begin{theorem}\label{thm:main}
Let $G$ and $K$ be groups, and let $F:\M(G)\to\M(K)$ be an isomorphism.
\begin{enumerate}[label=\textup{(\roman*)}]
\item The pullback $g:G\to K$ of $F$ is a group isomorphism. Consequently, for any groups $G$ and $K$,
\begin{equation}\label{eq:iso-types}
 \M(G)\cong\M(K)\quad\Longleftrightarrow\quad G\cong K.
\end{equation}
\item If $G\not\cong V_4$, then $g$ is the unique group isomorphism from $G$ to $K$ such that
\begin{equation}\label{eq:pointwise}
 F(X)=g[X]\qquad\text{for all }X\in\M(G).
\end{equation}
\end{enumerate}
In particular, $\Phi$ is an isomorphism for $G\not\cong V_4$. For $G\cong V_4$, we have $\Aut(\M(G))\cong S_3\times S_3$, where $S_3$ is the symmetric group of degree three.
\end{theorem}

We first prove that the pullback of $F$ is a group isomorphism. We use a variant of the set equation in the proof of \cite[Theorem~3.3]{PD}.

\begin{lemma}\label{lem:squares}
Let $G$ be a group and $S\in\M(G)$. If $z,u\in G$ satisfy
\begin{equation}\label{eq:squares-condition}
u\notin S\cup z^{-1}S,\qquad u^2\notin S,
\end{equation}
then the equation
\begin{equation}\label{eq:squares-equation}
P_{u^{-1}}\cdot P_{uz^{-1}}\cdot S=P_u\cdot A
\end{equation}
has a solution $A\in\M(G)$ if and only if $z\in S$.
\end{lemma}

\begin{proof}
If $z\in S$, then $A=u^{-1}S\cup z^{-1}S$ belongs to $\M(G)$ and
\[
P_u\cdot A=u^{-1}S\cup S\cup z^{-1}S\cup uz^{-1}S
=P_{u^{-1}}\cdot P_{uz^{-1}}\cdot S.
\]
Conversely, suppose that $A\in\M(G)$ satisfies \eqref{eq:squares-equation}. Since $1\in A$, we have
\[
u\in P_u\cdot A=u^{-1}S\cup S\cup z^{-1}S\cup uz^{-1}S.
\]
By \eqref{eq:squares-condition}, $u\notin u^{-1}S\cup S\cup z^{-1}S$. Thus $u\in uz^{-1}S$ and hence $z\in S$.
\end{proof}

Let $G$ and $K$ be groups, and let $F:\M(G)\to\M(K)$ be an isomorphism with pullback $g$. The proof of \cite[Lemma~3]{RI} does not use commutativity and yields
\begin{equation}\label{eq:pullback-inverses}
 g(x^{-1})=g(x)^{-1}\qquad\text{for any }x\in G.
\end{equation}

\begin{lemma}\label{lem:infinite-member}
If $z\in G$ has infinite order, then for every $S\in\M(G)$,
\begin{equation}\label{eq:infinite-member}
z\in S\quad\Longleftrightarrow\quad g(z)\in F(S).
\end{equation}
\end{lemma}

\begin{proof}
Fix $S\in\M(G)$ and let $T=F(S)$. Put $b=g(z)$. By Proposition~\ref{prop:TY}(1), $b$ has infinite order. Since $S$ and $T$ are finite, we may choose a positive integer $n$ such that
\[
 z^n\notin S\cup z^{-1}S,\quad z^{2n}\notin S,\qquad
 b^n\notin T\cup b^{-1}T,\quad b^{2n}\notin T.
\]
By Proposition~\ref{prop:TY}(2) and \eqref{eq:pullback-inverses}, $g(z^k)=b^k$ for all $k\in\mathbb Z$. Thus, for any $A\in\M(G)$,
\[
 P_{z^{-n}}\cdot P_{z^{n-1}}\cdot S=P_{z^n}\cdot A
 \quad\Longleftrightarrow\quad
 P_{b^{-n}}\cdot P_{b^{n-1}}\cdot T=P_{b^n}\cdot F(A).
\]
Since $F$ is surjective, it follows from Lemma~\ref{lem:squares} that $z\in S$ if and only if $b\in T$.
\end{proof}

\begin{proposition}\label{prop:pullback}
Let $G$ and $K$ be groups. If $F:\M(G)\to\M(K)$ is an isomorphism, then its pullback $g:G\to K$ is a group isomorphism.
\end{proposition}

\begin{proof}
By Theorem~\ref{thm:torsion-pullback-pre}, we only need to deal with the case that $G$ contains an element of infinite order. Since $g$ is bijective, it suffices to prove that $g(xy)=g(x)g(y)$. Fix $x,y\in G$. The proof is divided into two cases.

\textbf{Case 1:} $xy$ has infinite order. We may assume that $x,y\ne1$. By Lemma~\ref{lem:infinite-member}, we have
\[
g(xy)\in F(P_x\cdot P_y)=P_{g(x)}\cdot P_{g(y)}
=\{1,g(x),g(y),g(x)g(y)\}.
\]
Since $xy\notin\{1,x,y\}$ and $g$ is injective, we have $g(xy)=g(x)g(y)$.

\textbf{Case 2:} $t=xy$ has finite order. If both $x$ and $y$ have finite order, the assertion follows from Proposition~\ref{prop:TY}(3). If $x$ has infinite order, then by Case~1 and \eqref{eq:pullback-inverses},
\[
g(x)=g(ty^{-1})=g(t)g(y^{-1})=g(t)g(y)^{-1}.
\]
Similarly, if $y$ has infinite order, then
\[
g(y)=g(x^{-1}t)=g(x^{-1})g(t)=g(x)^{-1}g(t).
\]
In either case, $g(t)=g(x)g(y)$.
\end{proof}

In particular, $\M(G)\cong\M(K)$ implies $G\cong K$. Conversely, every isomorphism $g:G\to K$ induces an isomorphism $g^*:\M(G)\to\M(K)$. Thus \eqref{eq:iso-types} holds.

We proceed to show that \eqref{eq:pointwise} holds if $G\not\cong V_4$. By Proposition~\ref{prop:pullback} and Lemma~\ref{lem:normalize}, it suffices to prove that if $F$ is an automorphism of $\M(G)$ with identity pullback, then $F$ is the identity map. We consider finite groups, infinite torsion groups, and groups containing an element of infinite order.

\section{Finite groups}

Rago \cite[Lemma~7(1)]{Rago} proved the following result for nontrivial finite abelian groups.

\begin{lemma}\label{lem:finite-restriction}
Let $G$ be a group and let $F$ be an automorphism of $\M(G)$ with identity pullback. If $H$ is a finite subgroup of $G$, then $F(H)=H$ and the restriction $F|_{\M(H)}$ is an automorphism of $\M(H)$ with identity pullback.
\end{lemma}

\begin{proof}
Let $H=\{h_1,\ldots,h_n\}$. Since $H=P_{h_1}\cdots P_{h_n}$ and $F$ fixes each $P_{h_i}$, it follows that $F(H)=H$. Since $H$ is a subgroup of $G$, we have $A\cdot H=H$ if and only if $A\subseteq H$ for any $A\in\M(G)$. Therefore $F$ maps $\M(H)$ into itself. The same argument applied to $F^{-1}$ shows that the restriction $F|_{\M(H)}$ is also an automorphism of $\M(H)$ with identity pullback.
\end{proof}

Now let $G$ be a finite group and let $F\in\Aut(\M(G))$. For any $a\in G\setminus\{1\}$, put $G_a=G\setminus\{a\}$. Rago~\cite[Lemma~7(3) and the proof of Proposition~9]{Rago} used the sets $G_a$ to determine the automorphisms of $\M(G)$ for finite abelian groups $G\not\cong V_4$.

\begin{lemma}\label{lem:co-singletons}
Let $X\in\M(G)$. Then $X=G_a$ for some $a\ne1$ if and only if
\begin{equation}\label{eq:co-singletons}
X\ne G\qquad\text{and}\qquad P_g\cdot X=G\quad\text{for all }g\in G\setminus\{1\}.
\end{equation}
Consequently, $F$ permutes the sets $G_a$.
\end{lemma}

\begin{proof}
It is easy to verify that $G_a$ satisfies \eqref{eq:co-singletons} for any $a\ne1$. Conversely, suppose that $X$ satisfies \eqref{eq:co-singletons}. If $a,b\in G\setminus X$ and $a\ne b$, put $g=ab^{-1}$. Then $g\ne1$ and $g^{-1}a=b\notin X$. Thus $a\notin P_g\cdot X$, which contradicts \eqref{eq:co-singletons}. Hence $X=G_a$ for some $a\ne1$.

By Lemma~\ref{lem:pullback-pre}, $F$ permutes the sets $P_g$ with $g\ne1$. Since $F(G)=G$, it follows from \eqref{eq:co-singletons} that $F$ permutes the sets $G_a$.
\end{proof}

\begin{lemma}\label{lem:stabilizer}
If $Q\in\M(G)$ and $\StabL(Q)=\{1\}$, then for $a\neq1$,
\begin{equation}\label{eq:left-member}
a\notin Q\quad\Longleftrightarrow\quad Q\mid_L G_a.
\end{equation}
\end{lemma}

\begin{proof}
We first verify that
\begin{equation}\label{eq:stabilizer-product}
Q\cdot(G\setminus Q^{-1}a)=G\setminus\StabL(Q)a.
\end{equation}
For $y\in G$,
\[
\begin{aligned}
y\notin Q\cdot(G\setminus Q^{-1}a)
&\Longleftrightarrow Q^{-1}y\subseteq Q^{-1}a\\
&\Longleftrightarrow Q^{-1}y=Q^{-1}a\\
&\Longleftrightarrow y^{-1}Q=a^{-1}Q\\
&\Longleftrightarrow ya^{-1}\in\StabL(Q).
\end{aligned}
\]

If $a\notin Q$, then $Z:=G\setminus Q^{-1}a$ contains $1$, and \eqref{eq:stabilizer-product} gives $Q\cdot Z=G_a$. Conversely, if $Q\mid_L G_a$, then $Q\subseteq G_a$ and hence $a\notin Q$.
\end{proof}

\begin{lemma}\label{lem:high-order}
Let $x$ be an element of $G$ with $\ord(x)>2$. If $F(P_x)=P_x$, then $F(G_x)=G_x$.
\end{lemma}

\begin{proof}
Since $\ord(x)>2$, we have $\StabL(P_x)=\{1\}$. By Lemma~\ref{lem:stabilizer}, for any $a\ne1$,
\[
P_x\mid_L G_a\quad\Longleftrightarrow\quad a\notin P_x\quad\Longleftrightarrow\quad a\ne x.
\]
Since $F(P_x)=P_x$, Lemma~\ref{lem:co-singletons} now gives $F(G_x)=G_x$.
\end{proof}

In Lemmas~\ref{lem:completion}--\ref{lem:four-points}, we assume that $F$ has identity pullback.

\begin{lemma}\label{lem:completion}
If $F(G_a)=G_a$ for every $a\in G\setminus\{1\}$, then $F$ is the identity map.
\end{lemma}

\begin{proof}
We prove by induction on $|X|$ that $F(X)=X$ for any $X\in\M(G)$. The case $|X|=1$ is clear.

Since $F(P_h)=P_h$ for any $h\in G$, we have
\begin{equation}\label{eq:stab-preserve}
\begin{aligned}
h\in\StabL(X)
&\Longleftrightarrow P_h\cdot X=X\\
&\Longleftrightarrow P_h\cdot F(X)=F(X)\\
&\Longleftrightarrow h\in\StabL(F(X)).
\end{aligned}
\end{equation}
Put $D=\StabL(X)=\StabL(F(X))$. Then $D$ acts on $X$ by left multiplication, i.e., $h\cdot x=hx$ for $h\in D$ and $x\in X$.

If $D=\{1\}$, then for each $a\neq1$, Lemma~\ref{lem:stabilizer} gives
\[
a\notin X\ \Longleftrightarrow\ X\mid_L G_a
\ \Longleftrightarrow\ F(X)\mid_L G_a
\ \Longleftrightarrow\ a\notin F(X).
\]
Hence $F(X)=X$.

If $D\ne\{1\}$, then $X$ is a disjoint union of the orbits $Dx$, which are right cosets of $D$.
Let $A$ be a set of representatives of these cosets with $1\in A$. Then
\[
X=D\cdot A,\qquad |A|=|X|/|D|<|X|.
\]
By Lemma~\ref{lem:finite-restriction} and the induction hypothesis,
\[
F(X)=F(D)\cdot F(A)=D\cdot A=X.\qedhere
\]
\end{proof}

For $G$ nonabelian and $a\in G\setminus\{1\}$, we distinguish the following two cases in the proof of Theorem~\ref{thm:finite}.

\textbf{Case 1:} $\ord(a)>2$. By Lemma~\ref{lem:high-order}, we have $F(G_a)=G_a$.

\textbf{Case 2:} $\ord(a)=2$. We shall use Lemmas~\ref{lem:proper}, \ref{lem:four-points} and~\ref{lem:dihedral} to show that $F(G_a)=G_a$.

\begin{lemma}\label{lem:proper}
Let $t\in G$ be an involution and let $H$ be a proper subgroup of $G$ containing $t$. If $|H|>2$ and the restriction of $F$ to $\M(H)$ is the identity map, then $F(G_t)=G_t$.
\end{lemma}

\begin{proof}
By Lemmas~\ref{lem:co-singletons} and~\ref{lem:high-order}, $F(G_t)=G_u$ for some involution $u\in G$. Suppose that $u\ne t$. Take $c\in H\setminus\{1,t\}$, with $c=u$ if $u\in H$. Put $H_c=H\setminus\{c\}$. Then $t\in H_c$ and $u\notin H_c$.

If $gH_c=H_c$ for some $g\in G$, then $g\in H$ and $H\setminus\{gc\}=H\setminus\{c\}$. Thus $g=1$ and $\StabL(H_c)=\{1\}$. By Lemma~\ref{lem:stabilizer},
\[
H_c\nmid_L G_t,\qquad H_c\mid_L G_u,
\]
a contradiction since $F(H_c)=H_c$ and $F(G_t)=G_u$. Hence $u=t$.
\end{proof}

\begin{lemma}\label{lem:four-points}
Let $t\in G$ be an involution. If there exists $x\in G$ such that
\[
tx\neq xt,\qquad\ord(x)>2,\qquad\ord(tx)>2,
\]
then $F(G_t)=G_t$.
\end{lemma}

\begin{proof}
Put $Q=P_x\cdot P_t=\{1,t,x,xt\}$. Then $F(Q)=Q$. Since $xt=t(tx)t$, $\ord(xt)=\ord(tx)>2$. Thus $t$ is the only involution in $Q$.

Let $L=\StabL(Q)$. Then $L\subseteq Q$ and $|L|$ divides $|Q|=4$. If $L\ne\{1\}$, then by Cauchy's theorem $L$ contains an involution, which must be $t$. Thus $tx\in tQ=Q$, which implies $tx=xt$, a contradiction. Hence $L=\{1\}$.

By Lemmas~\ref{lem:co-singletons} and~\ref{lem:high-order}, $F(G_t)=G_u$ for some involution $u\in G$. It follows from Lemma~\ref{lem:stabilizer} that
\[
t\in Q\ \Longleftrightarrow\ Q\nmid_L G_t
\ \Longleftrightarrow\ Q\nmid_L G_u
\ \Longleftrightarrow\ u\in Q.
\]
Thus $u=t$ and $F(G_t)=G_t$.
\end{proof}

\begin{lemma}\label{lem:dihedral}
Let
\[
G=\langle r,t\mid r^n=t^2=1,\ trt=r^{-1}\rangle,\qquad n\geq3,
\]
be the dihedral group of order $2n$, where $r$ is a rotation of order $n$ and $t$ is a reflection. Then every automorphism of $\M(G)$ whose pullback is the identity map fixes $G_t$.
\end{lemma}

\begin{proof}
Put $W=\{1\}\cup\{r^it:1\leq i<n\}$. Then $tW=Wt=G\setminus W$. Since $(r^it)(r^jt)=r^{i-j}$ and $n\geq3$, we have
\begin{equation}\label{eq:W}
\begin{aligned}
W^2&=W\cup\{r^{i-j}:1\leq i,j<n\}=W\cup\langle r\rangle=G_t,\\
P_t\cdot W&=W\cdot P_t=G.
\end{aligned}
\end{equation}

Let $F$ be an automorphism of $\M(G)$ with identity pullback. By Lemma~\ref{lem:co-singletons}, $F(G_t)=G_u$ for some $u\ne1$. Applying $F$ to \eqref{eq:W}, we obtain
\[
Y^2=G_u,\qquad Y\cup tY=Y\cup Yt=G,
\]
where $Y=F(W)$. Since $u\notin Y^2$, we have $Y\cap Y^{-1}u=\emptyset$ and hence
\[
|G|=|Y\cup tY|\leq 2|Y|=|Y\cup Y^{-1}u|\leq |G|.
\]
Both $Y\cup tY$ and $Y\cup Yt$ are therefore disjoint unions, so
\begin{equation}\label{eq:tY}
tY=G\setminus Y=Yt,\qquad tYt=Yt^2=Y.
\end{equation}
By \eqref{eq:tY}, $r^i\in Y$ implies $r^{-i}=tr^it\in Y$. Since $(r^it)^{-1}=r^it$, we have $Y^{-1}=Y$. It follows that
\[
Y\cap Y^{-1}t=Y\cap Yt=\emptyset,
\]
so $t\notin Y^2=G_u$. Thus $u=t$ and $F(G_t)=G_t$.
\end{proof}

\begin{theorem}\label{thm:finite}
Let $G$ be a finite group with $G\not\cong V_4$. Then every automorphism of $\M(G)$ whose pullback is the identity map is itself the identity map. Consequently, $\Phi$ is a group isomorphism.
\end{theorem}

\begin{proof}
By Theorem~\ref{thm:rago-pre}, we may assume that $G$ is nonabelian. Let $F$ be an automorphism of $\M(G)$ with identity pullback. We prove by induction on $|G|$ that $F$ is the identity map. By Lemmas~\ref{lem:high-order} and~\ref{lem:completion}, it suffices to show that $F(G_t)=G_t$ for every involution $t\in G$.

Fix such a $t$. Suppose that there exists a proper subgroup $H$ of $G$ containing $t$ such that $H\not\cong C_2$ and $H\not\cong V_4$. By Lemma~\ref{lem:finite-restriction} and the induction hypothesis, $F|_{\M(H)}$ is the identity map. Hence $F(G_t)=G_t$ by Lemma~\ref{lem:proper}.

Suppose now that every proper subgroup of $G$ containing $t$ is isomorphic to $C_2$ or $V_4$. If $t\in Z(G)$, take $y\in G$ with $m=\ord(y)>2$, which is possible since $G$ is nonabelian. Then
\[
\langle t,y\rangle\cong
\begin{cases}
C_2\times C_m & \text{if }t\notin\langle y\rangle,\\
C_m & \text{if }t\in\langle y\rangle.
\end{cases}
\]
In either case, $\langle t,y\rangle$ is a proper subgroup of $G$ isomorphic to neither $C_2$ nor $V_4$, a contradiction. Thus $t\notin Z(G)$.

Take $x\in G$ such that $tx\ne xt$. Since every proper subgroup of $G$ containing $t$ is abelian, we have $G=\langle t,x\rangle$. The proof is divided into two cases.

\textbf{Case 1:} At least one of $x$ and $tx$ is an involution. Replacing $x$ by $tx$ if necessary, we may assume that $x$ is an involution. Put $r=xt$. Then we have
\[
\ord(r)\geq3,\qquad trt=tx=r^{-1}.
\]
Thus $G=\langle r,t\rangle$ is a dihedral group with $t$ as a reflection. By Lemma~\ref{lem:dihedral}, we have $F(G_t)=G_t$.

\textbf{Case 2:} $\ord(x)>2$ and $\ord(tx)>2$. By Lemma~\ref{lem:four-points}, we have $F(G_t)=G_t$.

Therefore $F$ is the identity map.

By Theorem~\ref{thm:torsion-pullback-pre}, the pullback of an automorphism of $\M(G)$ is also an automorphism of $G$ since $G$ is torsion. Hence, by \cite[Lemma~2.5]{PD}, $\Phi$ is an isomorphism, which completes the proof.
\end{proof}

\section{Infinite torsion groups}

\begin{proposition}\label{prop:square-rigid}
Let $G$ be a group with infinitely many distinct squares. Then every automorphism of $\M(G)$ whose pullback is the identity map is itself the identity map.
\end{proposition}

\begin{proof}
Let $F$ be an automorphism of $\M(G)$ with identity pullback. Fix $S\in\M(G)$ and let $T=F(S)$. We proceed to show that $S\subseteq T$. Take~$z\in S$~and~put
\[
E=S\cup T\cup z^{-1}S\cup z^{-1}T.
\]
Since $E$ is finite and $G$ has infinitely many distinct squares, we may choose $u\in G$ such that
\[
u^2\notin S\cup T\cup\{x^2:x\in E\}.
\]
Then $u\notin E$ and $u^2\notin S\cup T$.

By Lemma~\ref{lem:squares}, there exists $A\in\M(G)$ such that
\[
P_{u^{-1}}\cdot P_{uz^{-1}}\cdot S=P_u\cdot A.
\]
Applying $F$ to the above equation and using $F(P_x)=P_x$ for any $x\in G$ gives that
\[
P_{u^{-1}}\cdot P_{uz^{-1}}\cdot T=P_u\cdot F(A).
\]
By Lemma~\ref{lem:squares} again, $z\in T$. We have shown that $S\subseteq T$. The same argument applied to $F^{-1}$ shows that $T\subseteq S$. Hence $F(S)=S$, which completes the proof.
\end{proof}

A group is said to be locally finite if each of its finitely generated subgroups is finite.

\begin{lemma}\label{lem:finite-squares}
A torsion group with only finitely many distinct squares is locally finite.
\end{lemma}

\begin{proof}
Let $G$ be such a group and let $L$ be a finitely generated subgroup of $G$. Put $V=\{x^2:x\in G\}$. Since $h x^2h^{-1}=(hxh^{-1})^2$, $L$ acts on $V$ by conjugation, i.e.,
\[
h\cdot v=hvh^{-1}\qquad(h\in L,\ v\in V).
\]
The kernel of this action is
\[
N=\{h\in L:hv=vh\text{ for all }v\in V\}.
\]
Since $[L:N]\leq |V|!$, $N$ is finitely generated by Schreier's lemma.

For any $h\in N$, we have $h^2\in N\cap V\subseteq Z(N)$. Thus $N/Z(N)$ is a finitely generated abelian group of exponent at most $2$ and hence is finite. By Schreier's lemma, $Z(N)$ is finitely generated. Since $Z(N)$ is abelian and torsion, it is finite. Hence $N$ and $L$ are finite.
\end{proof}

\begin{theorem}\label{thm:infinite-torsion}
Let $G$ be an infinite torsion group. Then every automorphism of $\M(G)$ whose pullback is the identity map is itself the identity map.
\end{theorem}

\begin{proof}
By Proposition~\ref{prop:square-rigid} and Lemma~\ref{lem:finite-squares}, we only need to deal with the case that $G$ is locally finite. Let $F$ be an automorphism of $\M(G)$ with identity pullback and let $S\in\M(G)$. Since $G$ is infinite and locally finite, there exists a finite subgroup $H$ of $G$ such that $S\subseteq H$ and $|H|>4$. By Lemma~\ref{lem:finite-restriction} and Theorem~\ref{thm:finite}, the restriction $F|_{\M(H)}$ itself is the identity map. Hence $F(S)=S$, which completes the proof.
\end{proof}

\section{Non-torsion groups}

\begin{theorem}\label{thm:infinite-induced}
Let $G$ and $K$ be groups and assume that $G$ contains an element of infinite order. If $F:\M(G)\to\M(K)$ is an isomorphism with pullback $g$, then $F=g^*$.
\end{theorem}

\begin{proof}
Let $a\in G$ be an element of infinite order. Then the squares $a^{2n}$, $n\in\mathbb N$, are pairwise distinct. By Proposition~\ref{prop:pullback} and Lemma~\ref{lem:normalize}, $(g^*)^{-1}\circ F$ is an automorphism of $\M(G)$ with identity pullback. Hence $(g^*)^{-1}\circ F$ is the identity map by Proposition~\ref{prop:square-rigid} and so $F=g^*$.
\end{proof}

\begin{proof}[Completion of the proof of Theorem~\ref{thm:main}]
By Theorem~\ref{thm:infinite-induced}, we only need to deal with the case that $G$ is torsion and $G\not\cong V_4$. By Lemma~\ref{lem:normalize} and Theorems~\ref{thm:finite} and~\ref{thm:infinite-torsion}, we have $F=g^*$. The uniqueness of $g$ follows from Lemma~\ref{lem:pullback-pre}.

Taking $K=G$ in \eqref{eq:pointwise}, we see that $\Phi$ is an isomorphism if $G\not\cong V_4$. If $G\cong V_4$, then $\Aut(\M(G))\cong S_3\times S_3$ by Rago~\cite[Example~2]{Rago}.
\end{proof}

\enlargethispage{5\baselineskip}

\end{document}